\documentclass[11pt,a4paper]{article}
\usepackage{amssymb,geometry,hyperref}
\title{Why a Proof of the Unprovability of AC from ZF+BPI Without the Full Halpern--L\"auchli Theorem Is Flawed}
\author{Nedeljko Stefanovi\'c}

\begin{document}
	\maketitle
	
	\begin{center}
		\small\emph{This was known to the author in 2021 and was not obtained using AI.}
	\end{center}
	
	\begin{abstract}
		Miroslav Repick\'y gave in \cite{r} a flawed proof of the Halpern--L\'evy theorem, which states that BPI holds in the Cohen symmetric model. In doing so, the ``proof'' avoids the full Halpern--L\"auchli theorem, using only its elementary (one-dimensional) case. Here we point out two errors, the first of which is easily fixable, while the second is unfixable. Moreover, there is a simple derivation of the full Halpern--L\"auchli theorem from the Halpern--L\'evy theorem, meaning that deriving the Halpern--L\'evy theorem from the elementary case of the Halpern--L\"auchli theorem would allow one to derive the full Halpern--L\"auchli theorem from its elementary case.
	\end{abstract}
	
	\begin{description}
		\item[Page 543, line 19:] The Cohen symmetric model is actually $M=\mathrm{HOD}^{V[G]}(A\cup\{A\})$. Later on, the set $A$ is used as a parameter. The fix amounts to replacing $M=\mathrm{HOD}^{V[G]}(A)$ with $M=\mathrm{HOD}^{V[G]}(A \cup \{A\})$.
		
		\item[Page 545, lines 18--19:] The argument does not rule out the existence of an ideal $J$ of $B$ in $\mathrm{OD}^{V[G]}[A, f^\frown h]$ such that $I \subsetneq J$ and there is no $x \in J \setminus I$ with $x \in \mathrm{OD}^{V[G]}[A, f^\frown h]$.
		
		In fact, $B\in M=\mathrm{HOD}^{V[G]}(A\cup\{A\})\cap\mathrm{OD}^{V[G]}[A,f]$. Consequently, $J\setminus I\subseteq B\subseteq\mathrm{HOD}^{V[G]}(A\cup\{A\})$. However, it does not follow from this that $J\setminus I\subseteq\mathrm{OD}^{V[G]}(A\cup\{A\})$, or rather, $J\setminus I\cap\mathrm{OD}^{V[G]}(A\cup\{A\})\neq\emptyset$, which is what we actually need.
		
		This error is irreparable. In fact, the ideal $I$ is indeed maximal, which is proven in the correct proof of the Halpern--L\'evy theorem, where the full Halpern--L\"auchli theorem is used.
	\end{description}
	
	The full Halpern--L\"auchli theorem is derived in \cite{s} from the validity of BPI in the Cohen symmetric model.

\end{document}